\documentclass[11pt]{article}
\usepackage{amsmath,amssymb,amsthm,booktabs,microtype,tikz,float}
\usepackage[a4paper,margin=1in]{geometry}
\usepackage[hidelinks]{hyperref}
\newtheorem{theorem}{Theorem}\newtheorem{lemma}[theorem]{Lemma}
\newcommand{\cf}{\chi_{f}}\newcommand{\one}{\mathbf 1}
\title{An infinite family of fractionally 4-critical planar triangulations}
\author{Zhou Guofei\footnote{Email: gfzhou@nju.edu.cn}
\\
{\small School of Mathematics, Nanjing University, Nanjing 210093, China}
 }
\date{}
\begin{document}
\maketitle
\begin{abstract}
For every $t\ge1$ we construct in this paper a fractionally $4$-critical planar triangulation $G_t$ on $15t+4$ vertices by joining $t$ copies of one 19-vertex graph. Its independence number is exactly $6t$, and its Hall ratio satisfies $\rho(G_t)<4=\cf(G_t)$. Thus the same family refutes both the subgraph-ratio and finiteness conjectures of Gimbel, K\"undgen, Li, and Thomassen. \end{abstract}

\section{The construction}
A graph $G$ is \emph{fractionally $4$-critical} if its fractional chromatic number is four and $\cf(H)<4$ for every proper subgraph $H$ of $G$. Gimbel, K\"undgen, Li, and Thomassen give five planar examples, including the icosahedral graph \cite{gklt}. Their Conjecture~3.7 asserts that there are only finitely many planar fractionally $4$-critical graphs. Their Conjecture~3.5 asserts that a planar graph has fractional chromatic number four if and only if it contains a nonempty subgraph $H$ with $|V(H)|=4\alpha(H)$ \cite{gklt}, where $\alpha(H)$ is the independence number of $H$. The Hall ratio, is defined by $\rho(G)=\max_{H\subseteq G,\,|V(H)|>0}|V(H)|/\alpha(H)$. The following family gives infinitely many counterexamples to the forward implication in Conjecture~3.5 and disproves Conjecture~3.7.

For ordinary coloring, the Haj\'os join combines two $k$-critical graphs ($k\ge3$) by deleting an edge $u_iv_i$ in each, identifying $u_1$ with $u_2$, and adding $v_1v_2$ \cite{hajos,urquhart}. In a $(k-1)$-coloring of either edge-deleted graph the two endpoints must receive the same color. This forces a conflict on the new edge. The fractional case already behaves differently for two copies of $K_4$. Their Haj\'os join is the Moser spindle, whose fractional chromatic number is $7/2$ \cite{gklt}.

We can check the obstruction directly. Denote by $z$ the above identified vertex and by $a,d$ the ends of the new edge. The remaining vertices form two triangles $abc$ and $def$, and $z$ is adjacent to $b,c,e,f$. An independent set has size at most two. One containing $z$ can add at most one of $a,d$, and one avoiding $z$ meets each triangle at most once. Conversely the consecutive pairs in the cyclic list $z,a,e,b,f,c,d$ (including $dz$) are independent. Giving each pair mass $1/2$ covers every vertex exactly once, proving $\cf=7/2$. Our gluing instead controls the amount of overlap at a boundary pair, a quantity that can vary continuously in a fractional coloring.

Odd cycles give an elementary family at fractional thresholds approaching two. The $2r+1$ rotations of a maximum independent set in $C_{2r+1}$ cover each vertex $r$ times, so $\cf(C_{2r+1})=(2r+1)/r$ by the independence-number lower bound. Deleting any edge leaves a bipartite graph. A related construction of Gujgiczer and Simonyi \cite{gs} produces induced subgraphs of Schrijver graphs that are vertex-critical for the fractional chromatic number. They also determine which individual edges are critical in those graphs. Here criticality requires a strict decrease on deleting every edge of the triangulation.

\begin{theorem}\label{th:main}
For every integer $t\ge1$, there exists a fractionally $4$-critical maximal planar graph $G_t$ satisfying
\[
 |V(G_t)|=15t+4,\qquad \alpha(G_t)=6t,\qquad \rho(G_t)<4=\cf(G_t).
\]
These graphs are pairwise nonisomorphic.
\end{theorem}

\begin{figure}[htbp]\centering
\begin{tikzpicture}[x=1cm,y=1cm,line cap=round,line join=round,
  vertex/.style={circle,draw,fill=white,inner sep=1pt,minimum size=4.8mm,font=\small},
  heavy/.style={vertex,double,double distance=.65pt,line width=.35pt}]
\coordinate (v0) at (0.401,0.435);
\coordinate (v1) at (0.000,2.550);
\coordinate (v2) at (5.200,-2.200);
\coordinate (v3) at (1.069,-1.470);
\coordinate (v4) at (-0.401,0.435);
\coordinate (v5) at (-0.998,0.965);
\coordinate (v6) at (-2.645,-0.430);
\coordinate (v7) at (-5.200,-2.200);
\coordinate (v8) at (0.000,-1.840);
\coordinate (v9) at (-1.069,-1.470);
\coordinate (v10) at (0.000,-1.018);
\coordinate (v11) at (-1.581,-1.189);
\coordinate (v12) at (-2.066,-0.638);
\coordinate (v13) at (-3.841,-1.620);
\coordinate (v14) at (0.998,0.965);
\coordinate (v15) at (2.645,-0.430);
\coordinate (v16) at (1.581,-1.189);
\coordinate (v17) at (2.066,-0.638);
\coordinate (v18) at (3.841,-1.620);
\draw[line width=.48pt] (v0)--(v1);
\draw[line width=.48pt] (v0)--(v3);
\draw[line width=.48pt] (v0)--(v4);
\draw[line width=.48pt] (v0)--(v10);
\draw[line width=.48pt] (v0)--(v14);
\draw[line width=.48pt] (v0)--(v16);
\draw[line width=.48pt] (v0)--(v17);
\draw[line width=.48pt] (v1)--(v2);
\draw[line width=.48pt] (v1)--(v4);
\draw[line width=.48pt] (v1)--(v5);
\draw[line width=.48pt] (v1)--(v6);
\draw[line width=.48pt] (v1)--(v7);
\draw[line width=.48pt] (v1)--(v14);
\draw[line width=.48pt] (v1)--(v15);
\draw[line width=.48pt] (v2)--(v3);
\draw[line width=.48pt] (v2)--(v7);
\draw[line width=.48pt] (v2)--(v8);
\draw[line width=.48pt] (v2)--(v15);
\draw[line width=.48pt] (v2)--(v18);
\draw[line width=.48pt] (v3)--(v8);
\draw[line width=.48pt] (v3)--(v9);
\draw[line width=.48pt] (v3)--(v10);
\draw[line width=.48pt] (v3)--(v16);
\draw[line width=.48pt] (v3)--(v18);
\draw[line width=.48pt] (v4)--(v5);
\draw[line width=.48pt] (v4)--(v9);
\draw[line width=.48pt] (v4)--(v10);
\draw[line width=.48pt] (v4)--(v11);
\draw[line width=.48pt] (v4)--(v12);
\draw[line width=.48pt] (v5)--(v6);
\draw[line width=.48pt] (v5)--(v12);
\draw[line width=.48pt] (v6)--(v7);
\draw[line width=.48pt] (v6)--(v12);
\draw[line width=1.55pt] (v6)--(v13);
\draw[line width=.48pt] (v7)--(v8);
\draw[line width=.48pt] (v7)--(v9);
\draw[line width=.48pt] (v7)--(v13);
\draw[line width=.48pt] (v8)--(v9);
\draw[line width=.48pt] (v9)--(v10);
\draw[line width=.48pt] (v9)--(v11);
\draw[line width=.48pt] (v9)--(v13);
\draw[line width=.48pt] (v11)--(v12);
\draw[line width=.48pt] (v11)--(v13);
\draw[line width=.48pt] (v12)--(v13);
\draw[line width=.48pt] (v14)--(v15);
\draw[line width=.48pt] (v14)--(v17);
\draw[line width=.48pt] (v15)--(v17);
\draw[line width=1.55pt] (v15)--(v18);
\draw[line width=.48pt] (v16)--(v17);
\draw[line width=.48pt] (v16)--(v18);
\draw[line width=.48pt] (v17)--(v18);
\node[heavy] at (v0) {0};
\node[heavy] at (v1) {1};
\node[vertex] at (v2) {2};
\node[heavy] at (v3) {3};
\node[heavy] at (v4) {4};
\node[vertex] at (v5) {5};
\node[vertex] at (v6) {6};
\node[vertex] at (v7) {7};
\node[vertex] at (v8) {8};
\node[heavy] at (v9) {9};
\node[vertex] at (v10) {10};
\node[vertex] at (v11) {11};
\node[vertex] at (v12) {12};
\node[vertex] at (v13) {13};
\node[vertex] at (v14) {14};
\node[vertex] at (v15) {15};
\node[vertex] at (v16) {16};
\node[vertex] at (v17) {17};
\node[vertex] at (v18) {18};
\end{tikzpicture}
\caption{The block $A$ with its two port diagonals in bold, $6$--$13$ on the left and $15$--$18$ on the right. Reflection in the dotted axis interchanges the ports and fixes $1,10,8$. Double circles indicate weight two and single circles weight one.}\label{fig:block}
\end{figure}
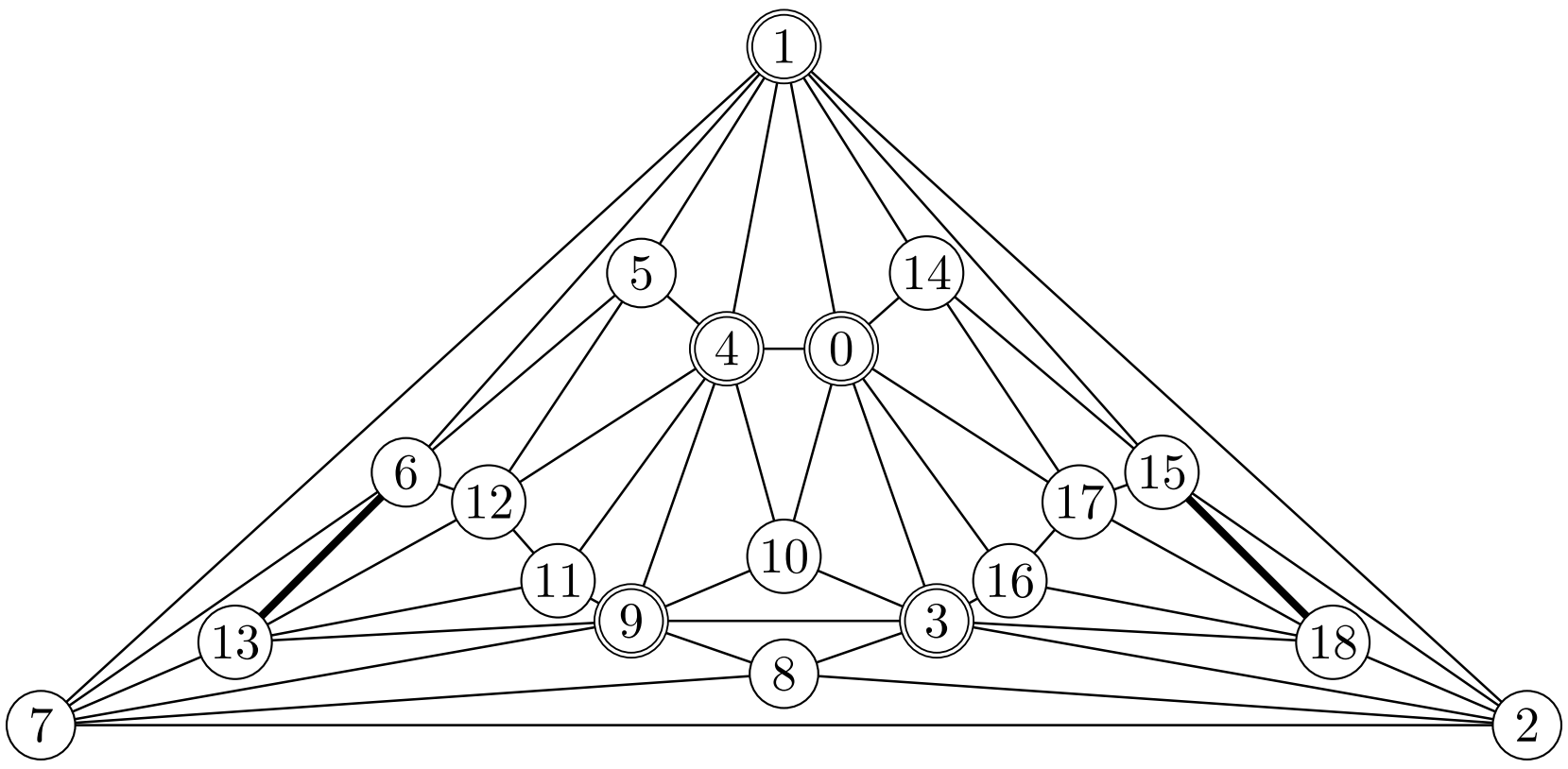

\begin{figure}[htbp]\centering
\begin{tikzpicture}[x=1cm,y=1cm,line cap=round,line join=round,
  corner/.style={draw,circle,fill=white,inner sep=1pt,minimum size=5mm,font=\small},
  pair/.style={draw,rounded corners=2pt,fill=white,inner sep=2pt,font=\small}]
\foreach \shift/\labeltop/\labelright/\labelbottom/\labelleft in {0/15/2/18/17,3.25/7/6/12/13}{
  \begin{scope}[xshift=\shift cm]
  \draw (0,.78)--(1.04,0)--(0,-.78)--(-1.04,0)--cycle;
  \ifdim\shift pt=0pt \draw[thick,dashed] (0,.78)--(0,-.78);
  \else \draw[thick,dashed] (-1.04,0)--(1.04,0); \fi
  \node[corner] at (0,.78) {\labeltop}; \node[corner] at (1.04,0) {\labelright};
  \node[corner] at (0,-.78) {\labelbottom}; \node[corner] at (-1.04,0) {\labelleft};
  \end{scope}}
\node at (1.63,0) {$+$}; \draw[->,thick] (4.94,0)--(6.04,0);
\begin{scope}[xshift=7.75cm]
  \draw (0,.78)--(1.04,0)--(0,-.78)--(-1.04,0)--cycle;
  \node[pair] at (0,.78) {$(15,7)$}; \node[pair] at (1.04,0) {$(2,6)$};
  \node[pair] at (0,-.78) {$(18,12)$}; \node[pair] at (-1.04,0) {$(17,13)$};
\end{scope}
\node at (0,-1.36) {$Q_1$ in $A_1$}; \node at (3.25,-1.36) {$P_2$ in $A_2$};
\node at (7.75,-1.36) {common four-cycle};
\end{tikzpicture}
\caption{The join $A_1\cup A_2$ along $Q_1$ and $P_2$. Delete the dashed diagonals and identify corners in matching positions. Each ordered pair at the right names one vertex, with its $A_1$ label first. For example, the vertical pair is the old diagonal of $Q_1$ and the opposite pair of $P_2$. Its two contributions to the weight bound therefore cancel.}\label{fig:join}
\end{figure}
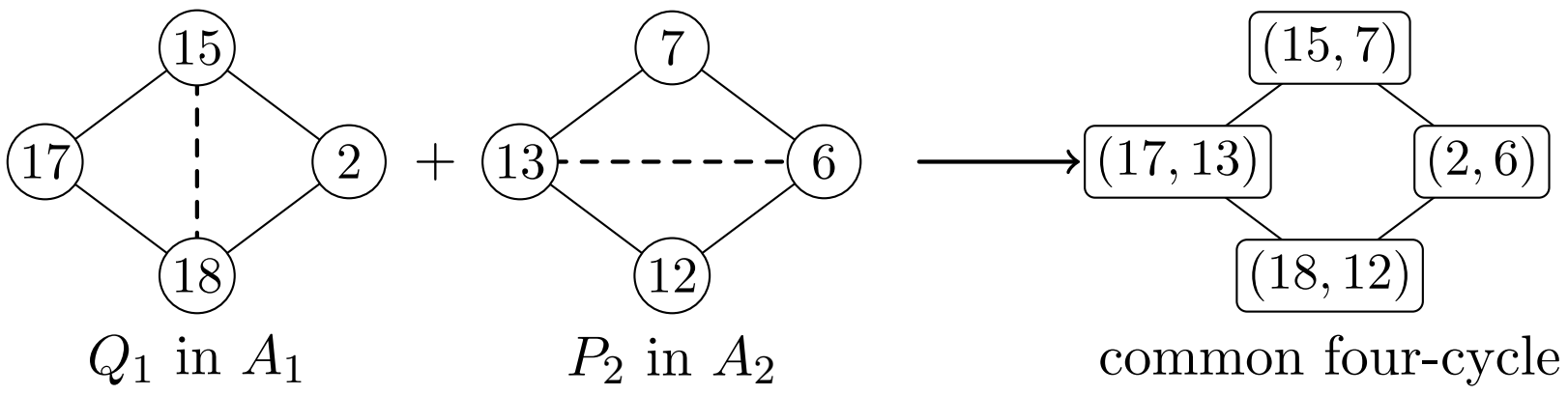

Figure~\ref{fig:block} defines the plane graph $A$. A \emph{port} is an ordered quadrilateral $X=(a,b,c,d)$ together with the edge $e_X=ac$ shared by the faces $abc$ and $acd$; $h_X=bd$ is not an edge. Opening the port means deleting $e_X$. The block has disjoint ports
\[
 P=(6,7,13,12),\qquad Q=(15,2,18,17).
\]
In $t$ disjoint copies $A_1,\ldots,A_t$, open $Q_i$ and $P_{i+1}$ for $1\le i<t$. If these tuples are $(a,b,c,d)$ and $(u,v,w,x)$, respectively, identify
\begin{equation}\label{eq:cross}
 (a,b,c,d)\ \sim\ (v,u,x,w).
\end{equation}
Figure~\ref{fig:join} shows the first join with the vertex labels of Figure~\ref{fig:block}. Make no other identifications. The unused end ports keep their diagonals. Each join glues two triangulated discs along their common chordless four-cycle; hence the result is a simple sphere triangulation. Its order is $19t-4(t-1)=15t+4$. In particular $G_1=A$: no end cap is needed.

Reflection in the vertical axis of Figure~\ref{fig:block} induces the involution
\begin{equation}\label{eq:sigma}
 \sigma=(0\ 4)(2\ 7)(3\ 9)(5\ 14)(6\ 15)(11\ 16)(12\ 17)(13\ 18).
\end{equation}
It fixes $1,8,10$, preserves the weights, and takes the ordered port $P$ to $Q$. We will use only this involution, not a classification of the automorphisms of $A$.

\section{Why a chain of blocks works}
A fractional coloring puts nonnegative masses on independent sets, covering each vertex with mass at least one. Its cost is the total mass, and $\cf$ is the minimum cost. We call a coloring \emph{strict} if its cost is less than four. The dual maximizes $y(V)$ over weights $y_v\ge0$ satisfying $y(I)\le1$ for each independent set $I$; the two optima agree \cite{su}. For a set $S$ write $w(S)=\sum_{v\in S}w_v$. The weights in Figure~\ref{fig:block} have total $24$, with weight two at $0,1,3,4,9$ and one elsewhere. For a port $X=(a,b,c,d)$ put
\[
 \delta_X(I)=\one_{\{a,c\}\subseteq I}-\one_{\{b,d\}\subseteq I}.
\]
The following lemma isolates all facts about the particular block used in the construction. Its proof is given in Section~\ref{sec:local}.

\begin{lemma}\label{lem:local}
\leavevmode\begin{enumerate}
\item For every independent set of $A-e_P-e_Q$, $w(I)\le6+\delta_P(I)+\delta_Q(I)$.
\item $A+h_P+h_Q$ has a proper four-coloring (all four corners of each port have different colors).
\item Each $A-f$, $f\in E(A)$, has a strict coloring. For $X=P,Q$, the same is true of $A+h_X-f$ whenever $f$ is $e_X$ or a boundary edge of $X$.
\end{enumerate}
\end{lemma}

\begin{proof}[Proof of Theorem~\ref{th:main}]
Give an identified vertex the sum of its two weights. The resulting weights total $24t$. Restrict an independent set of $G_t$ to the copies and sum the inequalities in Lemma~\ref{lem:local}(1). Each used port contributes the negative of the bias on its partner by~\eqref{eq:cross}. At either unused port the original diagonal is present, so its bias is nonpositive. Thus every independent set has weight at most $6t$. Dividing the vertex weights by $6t$ gives a feasible dual of value four. Conversely, the colorings in part (2) can be permuted successively to agree at every join. This proves $\cf(G_t)=4$.

Now delete an edge $f$. Figure~\ref{fig:deletion} illustrates how the position of $f$ determines the auxiliary graphs on the copies. They contain all edges of $G_t-f$ after identification; their extra edges are used solely to control the common boundary.
\begin{itemize}
\item If $f$ does not lie on a common four-cycle, it comes from just one copy. Use $A-f$ on that copy.
\item If $f$ belongs to a common four-cycle, use $A+h_X-f$ on \emph{both} incident copies, with $X$ their respective ports at this join.
\item On every remaining copy, let $X$ be its port toward the deletion in the linear order of the chain. Use the flipped graph $A-e_X+h_X$ there.
\end{itemize}
All these graphs have strict colorings by part (3), and all admit the four-coloring in part (2). On a join containing $f$, both boundaries induce $K_4-f$. At every other join, the copy nearer the deletion retains its original diagonal and the farther copy flips its diagonal. By~\eqref{eq:cross} this gives $K_4$ minus the \emph{same} pair on both sides. Disjointness of $P$ and $Q$ ensures that a change at one port does not change the other.

\begin{figure}[htbp]\centering
\begin{tikzpicture}[x=1cm,y=1cm,font=\small,line cap=round,
  blk/.style={draw,rounded corners=1.5pt,minimum width=1.75cm,minimum height=.58cm,inner sep=2pt},
  focus/.style={blk,line width=1pt}]
\node[anchor=west] at (-4.98,1.95) {\textbf{(a)}\quad $f$ in one block};
\node[blk] (l) at (-2.5,1.22) {$F_Q$}; \node[focus] (c) at (0,1.22) {$A-f$};
\node[blk] (r) at (2.5,1.22) {$F_P$};
\draw (l)--(c)--(r); \draw[dotted] (-4.32,1.22)--(l); \draw[dotted] (r)--(4.32,1.22);
\node[anchor=west] at (-4.98,.40) {\textbf{(b)}\quad $f$ on a common four-cycle};
\node[blk] (a1) at (-3.75,-.35) {$F_Q$}; \node[focus] (a2) at (-1.25,-.35) {$A+h_Q-f$};
\node[focus] (a3) at (1.25,-.35) {$A+h_P-f$}; \node[blk] (a4) at (3.75,-.35) {$F_P$};
\draw (a1)--(a2)--(a3)--(a4); \fill (0,-.35) circle (1.8pt);
\draw[thin] (0,-.42)--(0,-.74); \node[below,inner sep=1pt] at (0,-.74) {$f$ at this join};
\node[anchor=west] at (-4.98,-1.38) {\textbf{(c)}\quad Matching the overlap at a join};
\node[align=center] (left) at (-3.05,-2.42) {block $i$\\[2pt] $\lambda_i p_i^+$};
\node[align=center] (right) at (3.05,-2.42) {block $i+1$\\[2pt] $\lambda_{i+1}p_{i+1}^-$};
\draw (0,-1.95)--(.54,-2.42)--(0,-2.89)--(-.54,-2.42)--cycle;
\draw (-.54,-2.42)--(.54,-2.42);
\foreach \x/\y in {0/-1.95,0/-2.89,.54/-2.42,-.54/-2.42}{\fill (\x,\y) circle (1.6pt);}
\node[anchor=west,inner sep=2pt] at (.06,-1.92) {$u$}; \node[anchor=west,inner sep=2pt] at (.06,-2.92) {$v$};
\draw[->] (left.east)--(-.80,-2.42); \draw[->] (right.west)--(.80,-2.42);
\node at (0,-3.39) {$\lambda_i p_i^+ = \lambda_{i+1}p_{i+1}^- = p'$};
\end{tikzpicture}
\caption{Local colorings after deleting $f$. Boxes are auxiliary graphs, with $F_X=A-e_X+h_X$ denoting a flip at the port facing $f$. Heavy boxes contain the deletion. At the join in (b), the missing pair consists of the ends of $f$. Panel (c) draws a common boundary as $K_4-uv$. Only $u,v$ can share a color. Mixing on the two sides gives this pair the same mass $p'$.}\label{fig:deletion}
\end{figure}
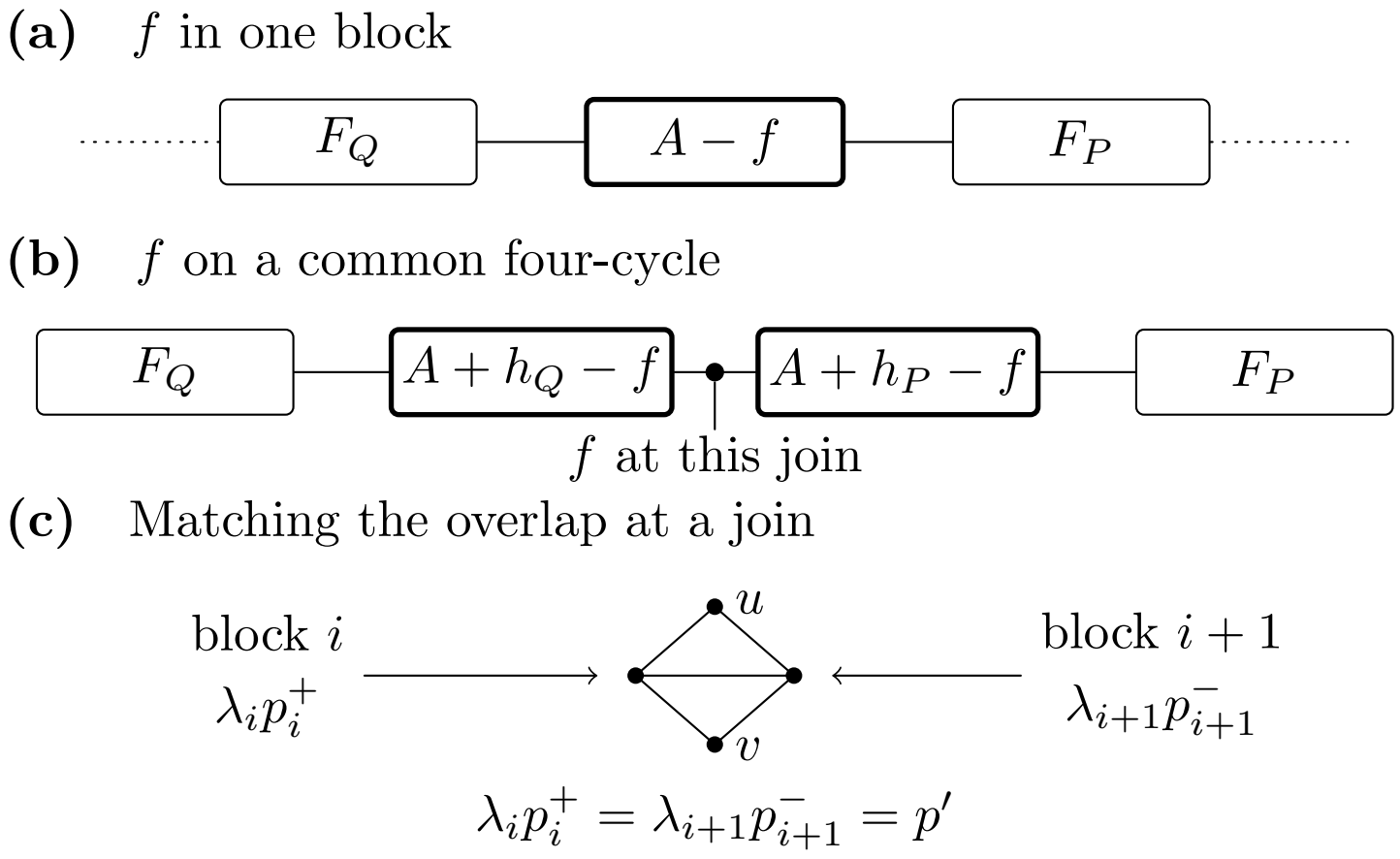

It remains to make the strict colorings agree at the joins. Normalize each coloring to unit coverage at each vertex: transfer excess mass from a class $I$ containing a vertex $v$ to $I\setminus\{v\}$. This does not change the cost or the other vertex coverages. On a boundary $S$ inducing $K_4$ minus a pair, only that pair can occur as a two-element trace $I\cap S$. If its mass is $p$ and the local cost is $c<4$, summing the four unit coverages gives $4\le c+p$. In particular, $p>0$ at every used port.

On copy $i$, mix its normalized strict coloring, with coefficient $\lambda_i$, with its ordinary four-coloring, with coefficient $1-\lambda_i$. The latter has pair mass zero at both ports. Write $p_i^+$ and $p_{i+1}^-$ for the two original pair masses at join $i$. Set $s_1=1$ and $s_{i+1}=s_i p_i^+/p_{i+1}^-$. Choose $0<\varepsilon<1/\max_i s_i$ and put $\lambda_i=\varepsilon s_i$. All mixtures remain strict and the two pair masses now agree at every join. This simultaneous choice works because the joins form a path.

Add empty-class mass to the cheaper mixtures so that all have the same cost $C<4$. On each boundary the pair mass, say $p'$, determines the entire trace distribution: the two singletons of the pair have mass $1-p'$ each, the other two singletons mass one each, and the empty trace mass $C-4+p'$. Thus the two sides agree on every trace. Glue from left to right. Within a trace of mass $m>0$, give the union of a left class of mass $x$ and a right class of mass $y$ mass $xy/m$. The unions are independent, and summing over either side recovers the other marginal. In particular the yet unused boundary of the last copy retains its trace distribution for the next join. The resulting coloring of $G_t-f$ has cost $C<4$. This also covers $t=1$, with no matching necessary. Since $G_t$ has no isolated vertex, each proper subgraph omits some edge and inherits a strict coloring.

In Figure~\ref{fig:block} the set $S=\{5,8,10,11,14,16\}$ is independent and avoids both ports. Its copies therefore form an independent set of size $6t$ in $G_t$. Conversely, every vertex has weight at least one, and we have shown that every independent set has weight at most $6t$. Hence $\alpha(G_t)=6t$, giving
\[
 4\alpha(G_t)-|V(G_t)|=24t-(15t+4)=9t-4>0.
\]
Thus $|V(G_t)|/\alpha(G_t)<4$. For every nonempty proper subgraph $H$ we have $|V(H)|/\alpha(H)\le\cf(H)<4$, by the independence-number bound and criticality. Taking the maximum over the finitely many nonempty subgraphs gives $\rho(G_t)<4=\cf(G_t)$. Distinct orders distinguish the graphs.
\end{proof}

In fact the chains remain $K_4$-free and 4-connected. In Figure~\ref{fig:block} every triangle bounds a face; no new triangle crosses a chordless seam. Thus there is no separating triangle, which in a simple triangulation of order at least five gives 4-connectivity. The degree-four vertex 5 survives in each copy, giving the matching upper bound on connectivity. At each corner of a seam the two original degrees add with a correction of $-3$ (two common edges and one deleted diagonal); the resulting degrees are $7,7,8,8$. All other degrees are unchanged, so the minimum and maximum degrees are four and eight. None of these observations is needed for criticality.

\section{The local proof}\label{sec:local}
For compact tables, we write labels $10,\ldots,18$ as \texttt{a,b,c,d,e,f,g,h,i}, respectively. A word denotes a set of vertices, not a path.

\paragraph{The independent-set bound.}
If both ends of an opened diagonal are chosen, discard either one. Its unit weight and the corresponding $+1$ bias disappear together, leaving $w(I)-\delta_P(I)-\delta_Q(I)$ unchanged. Hence both old diagonals may now be restored. Let $S$ be the set of ports at which the opposite pair $b,d$ is chosen. At the other ports add the edge $bd$. Each port in $S$ contributes three to the score (two unit weights and a negative bias); remove its two chosen vertices and their neighbors. Both ports cannot belong to $S$, since $7$ and $2$ are adjacent. By~\eqref{eq:sigma}, the case $S=\{Q\}$ reduces to $S=\{P\}$.

The following covers bound the remaining weight. A sign $+v$ chooses $v$, charging $w_v$ and removing its closed neighborhood; $-v$ excludes $v$. Each word on the right is a clique of the graph with the specified added edges. The words cover each still available vertex at least as often as its weight. Since an independent set takes at most one vertex per clique, the last column bounds its remaining weight.
\begin{center}\small
\begin{tabular}{@{}llll@{}}\toprule
$S$ & Choices & Clique cover & Budget left\\\midrule
$\varnothing$ & \texttt{-0 -1 -4} & \texttt{56c 39a 9bd 278 3gi efh} & 6\\
$\varnothing$ & \texttt{-0 -1 +4} & \texttt{67d 238 3gi efh} & 4\\
$\varnothing$ & \texttt{-0 +1}    & \texttt{389 39a bcd ghi} & 4\\
$\varnothing$ & \texttt{+0}       & \texttt{56c 9bd 789 2fi} & 4\\
$\{P\}$ & \texttt{-0} & \texttt{3a 3gi efh} & 3\\
$\{P\}$ & \texttt{+0} & \texttt{fi} & 1\\\bottomrule
\end{tabular}\end{center}
For example, in the last row vertices $7,12$ have been chosen at $P$, costing three, and vertex $0$ has weight two. Only $15,18$ remain, and they are adjacent. This proves part (1).

\paragraph{Four-colorings and a two-dimensional obstruction.}
The following six strings give ordinary colorings of $A+h_P+h_Q$. Digits in a string are read in vertex order starting at zero. Each of its four classes has weight six and meets each port exactly once. Any row proves part (2).
\begin{center}\small\begin{tabular}{rl@{\qquad}rl}
1 & \texttt{0101230320331223312} & 4 & \texttt{0213301302112010132}\\
2 & \texttt{0101232320330132213} & 5 & \texttt{2013132302030113102}\\
3 & \texttt{0213301021202310132} & 6 & \texttt{0213130320232110132}
\end{tabular}\end{center}
Let $K$ denote one of the deletion graphs in part (3). If $\cf(K)=4$, a dual solution $y$ of value four exists. Its mass on each class of each displayed coloring must be one: four numbers at most one sum to four. Thus $z=6y-w$ annihilates all the class-incidence rows. Their common nullspace has basis
\[
 6\one_{P}-w,\qquad 6\one_{Q}-w,
\]
where an indicator denotes the four vertices of the port. Indeed both vectors annihilate all rows, and are independent since the ports are disjoint and do not exhaust $V(A)$. For a rank witness take all four class rows of string 1, classes $0,1,2$ of each of strings 2 through 5, and class 0 of string 6, in that order. The corresponding $17\times17$ minor with ordered columns
\[
0,1,4,5,6,12,14,2,10,3,7,9,8,17,11,13,15
\]
has determinant one. Consequently $y$ is an affine combination of $w/6,\one_P,\one_Q$; the coefficients need not be nonnegative.

Suppose independent sets $I_j$ of $K$, with positive multiplicities $l_j$ of sum $m$, satisfy
\begin{equation}\label{eq:local}
 \frac16\sum_j l_jw(I_j)=\sum_j l_j|I_j\cap P|=\sum_j l_j|I_j\cap Q|=q>m.
\end{equation}
Then $\sum_j l_j y(I_j)=q$ for every such affine combination, yet dual feasibility gives $\sum_j l_j y(I_j)\le m$. This rules out value four. Since $K$ is four-colorable, it follows that $\cf(K)<4$.

\paragraph{Twenty-seven deletion cases.}
Under~\eqref{eq:sigma}, only $04,27,39$ are fixed edges: the other 48 edges occur in pairs. Table~\ref{tab:strict} has one row per orbit. In its first 22 rows take $K=A-f$; in its final five take the stronger test $K=A+h_P-f$, which also covers $A-f$. Applying $\sigma$ gives the five corresponding tests at $Q$. This proves all of part (3) once~\eqref{eq:local} is checked. For instance, in the first row the sets have weights $8,5,5$, and multiplicities $9,2,4$. Their total weight is $102=6\cdot17$; they meet $P$ with multiplicities $1,2,1$ and $Q$ with multiplicities $1,0,2$. Both weighted incidence totals are therefore 17, whereas $9+2+4=15$. The other rows use exactly the same calculation.

\begin{table}[H]\centering\small
\caption{Independent sets witnessing~\eqref{eq:local} for one edge per orbit. A word is a vertex set; its multiplicity appears in parentheses if larger than one. The last five rows also allow the extra edge $h_P=7$--$12$.}\label{tab:strict}
\begin{tabular}{@{}rlc@{}}\toprule
Deleted edge $f$ & Independent sets (with multiplicities) & $m<q$\\\midrule
$0,1$ & \texttt{019ci(9) 37ce(2) 269h(4)} & $15<17$ \\
$0,3$ & \texttt{0357bf(4) 246h 7acei} & $6<7$ \\
$0,4$ & \texttt{0468f(8) 7acfg 25adh} & $10<11$ \\
$0,10$ & \texttt{057abf(7) 269h 07acf} & $9<10$ \\
$0,14$ & \texttt{0269e(8) 37ch 24dh} & $10<11$ \\
$0,16$ & \texttt{0269g(7) 24dh 07cfg} & $9<10$ \\
$0,17$ & \texttt{0269h(7) 07ci 48deg(6)} & $14<15$ \\
$1,2$ & \texttt{129cg(6) 129ch 07cf} & $8<9$ \\
$1,5$ & \texttt{135dh(8) 246h 7acei} & $10<11$ \\
$1,6$ & \texttt{136bh(8) 07cf 25adh} & $10<11$ \\
$2,3$ & \texttt{234de(6) 2346h 07cf} & $8<9$ \\
$2,7$ & \texttt{257abeg(6) 27aceg 257abh} & $8<9$ \\
$2,8$ & \texttt{2468eg(7) 7acei 268abh} & $9<10$ \\
$3,8$ & \texttt{3468f(8) 246h 7acei} & $10<11$ \\
$3,9$ & \texttt{139ch(4) 26abh 7acei} & $6<7$ \\
$3,10$ & \texttt{13ach(7) 269h 37acf} & $9<10$ \\
$3,16$ & \texttt{346fg(8) 25adh 7acei} & $10<11$ \\
$3,18$ & \texttt{346ei(7) 26abh 37cei} & $9<10$ \\
$5,6$ & \texttt{0569f(8) 24dh 07ci} & $10<11$ \\
$5,12$ & \texttt{059cf(7) 26abh 57acfg} & $9<10$ \\
$11,12$ & \texttt{13bch(7) 246h 7abcfg} & $9<10$ \\
$11,13$ & \texttt{18abdh(7) 7acfg 25abdh} & $9<10$ \\
\midrule
$6,7$ & \texttt{3467f(7) 13bh(6) 25adh} & $14<15$ \\
$7,13$ & \texttt{347df(7) 059f(6) 26abh} & $14<15$ \\
$12,13$ & \texttt{13cdh(7) 269h 259eg(6)} & $14<15$ \\
$6,12$ & \texttt{069cf(7) 13bh(6) 24dh} & $14<15$ \\
$6,13$ & \texttt{246deg(7) 059i(7) 26adh} & $15<16$ \\
\bottomrule\end{tabular}
\end{table}
\section*{Acknowledgements}
This project is  supported by the National Natural Science Foundation of China (No. 12271246). 
\section*{AI Declaration}

We used ChatGPT to assist with the exploration of proof strategies and the preparation of this manuscript.

\end{document}